\documentclass[graybox]{SNmult}

\usepackage{type1cm}        
\usepackage{makeidx}         
\usepackage{graphicx}        
\usepackage{multicol}        
\usepackage[bottom]{footmisc}

\usepackage{newtxtext}       %
\usepackage[varvw]{newtxmath}       

\makeindex             

\usepackage{amsthm,tikz}
\let\pa\partial
\let\na\nabla

\newcommand{\R}{{\mathrm I}\!{\mathrm R}}

\begin{document}
\title*{A review on drift--diffusion equations for memristors: mathematical and numerical analysis}
\titlerunning{Review on drift--diffusion equations for memristors}
\author{Ansgar J\"ungel\orcidID{0000-0003-0633-8929}}
\authorrunning{A.\ J\"ungel} 
\institute{Institute of Analysis and Scientific Computing, TU Wien, Wiedner Hauptstra\ss e 8--10, 1040 Wien, Austria, \email{juengel@tuwien.ac.at}}

\maketitle

\abstract{Analytical results for the drift--diffusion equations for memristor devices are reviewed. The unknowns are the electron, hole, and oxide-vacancy densities, together with the electric potential, which is self-consistently coupled to the charge densities through the Poisson equation. Various diffusion models are examined, with particular emphasis on the existence of solutions and the boundedness of the carrier and vacancy densities. A structure-preserving Scharfetter--Gummel finite-volume approximation and its convergence are presented. The coupling of the memristor model to an external electric circuit is discussed, along with the implications of such coupled systems for learning and plasticity of networks. Finally, we highlight some open mathematical problems for future research.
}


\section{Introduction}

Neuromorphic computing is a brain-inspired paradigm that aims to improve the energy efficiency of artificial neural networks through specialized hardware and algorithms. This approach is becoming increasingly important in view of the growing computational demands of emerging artificial intelligence applications. Among the promising technologies for enabling neuromorphic computing, memristors have emerged as key candidates due to their potential to support energy-efficient, brain-inspired computation. A memristor can be seen as a two-terminal nonlinear resistor with memory that exhibits resistive switching. It mimics a biological synapse, whose conductance (the synaptic weight) is modified by the activity of the connected neurons \cite{IA20}. 

We focus on oxide-based memristors, which consist of a thin transition-metal oxide film (for instance titanium dioxide) between two metal electrodes \cite{Mla19}. Besides the electrons in the conduction
band and the holes in the valence band, they contain positively charged oxygen vacancies. Under an applied field, the vacancies drift and form filaments of oxygen-poor, conductive regions. The vacancies relax on a much slower time scale than the charge carriers, so that their distribution persists after the voltage has been switched off, which is the physical origin of the memory effect. The advantages of these devices are the low power consumption, the short switching time, and their nanosize. 

Several open questions underscore the need for a rigorous analysis of physics-based memristor models: the stability of the filaments, which is crucial for nonvolatile memory; the nonlinearity of the switching, which affects the accuracy of the weight updates in neuromorphic learning; and the fabrication challenges associated with the integration into existing semiconductor technologies.

Memristors can be described on very different levels: Compact models, which relate charge and flux through a state variable and are typically used in circuit simulation; atomistic and kinetic Monte Carlo models, which resolve the hopping of individual vacancies and reproduce conductive filaments, but are far too expensive at the device or circuit level; and, in between, the drift--diffusion models, the standard tool in semiconductor device simulation \cite{Jue09,Sel84}. In this review, we sketch the analytical results on such models presented in the papers \cite{HJP25,JJZ23,JN26,JSX26,JV24}, highlighting the key ideas and omitting technical details.

The paper is organized as follows. Sections \ref{sec.lin}--\ref{sec.fdb} treat linear, degenerate, and Fermi--Dirac diffusion models. We present a structure-preserving finite-volume approximation in Section \ref{sec.fvm}. Section \ref{sec.coupl} is concerned with the coupling with electric networks. Finally, we discus some perspectives and open problems in Section \ref{sec.open}.


\section{Linear diffusion}\label{sec.lin}

The scaled classical drift--diffusion equations for the electron density $n(x,t)$, hole density $p(x,t)$, oxygen-vacancy density $Q(x,t)$, and electric potential $V(x,t)$ read as
\begin{align}
  & \pa_t n = \operatorname{div} J_n, \quad 
  &&\partial_t p = -\operatorname{div}J_p, \quad
  &&\partial_t Q = -\operatorname{div}J_Q, \label{2.mass} \\
  & J_n = \nabla n-n\nabla V, \quad
  &&J_p = -(\nabla p+p\nabla V), \quad
  &&J_Q = -(\nabla Q+Q\nabla V), \label{2.flux} \\
  & \Delta V = n-p-Q+A(x) &&\mbox{in }\Omega,\ t>0, \label{2.V}
\end{align}
where $\Omega\subset \R^d$ with $d\le 3$ is a bounded domain, $A(x)$ is the given density of immobile acceptor atoms, and $J_n$, $J_p$, $J_Q$ are the current densities. For simplicity of the presentation, we neglect recombination--generation terms and we have set the Debye length equal to one. The equations are supplemented with the initial conditions
\begin{align}\label{2.ic}
  n(\cdot,0)=n_I, \quad p(\cdot,0)=p_I, \quad Q(\cdot,0)=Q_I
  \quad\mbox{in }\Omega.
\end{align}
We decompose $\pa\Omega=\Gamma_D\cup\Gamma_N$, where $\Gamma_D\cap\Gamma_N = \emptyset$, $\Gamma_D$ is the union of Ohmic contacts (also called terminals) and $\Gamma_N$ models the insulating boundary segments:
\begin{align}
  n = n_D, \quad p=p_D, \quad V=V_D 
  &\quad\mbox{on }\Gamma_D,\ t>0, \label{2.dir} \\
  J_n\cdot\nu = J_p\cdot\nu = \na V\cdot\nu = 0
  &\quad\mbox{on }\Gamma_N,\ t>0, \label{2.neu} \\
  J_Q\cdot\nu = 0 &\quad\mbox{on }\pa\Omega,\ t>0. \label{2.neuQ}
\end{align}
The Dirichlet boundary conditions for the densities can be derived by assuming charge neutrality and thermal equilibrium \cite[Sec.\ 5.1]{Sel84}. Retaining second-order terms in the approximation yields Robin-type boundary conditions \cite{Yam95}. Since the vacancies are supposed not to leave the domain, we have imposed Neumann conditions for $Q$ on the whole boundary $\pa\Omega$. The boundary potential $V_D$ is the sum of the (given) built-in potential and the applied voltage. Robin boundary conditions for $V$ have been suggested in \cite{BFPR14}. Diffusive memristor models were introduced in, for instance, \cite{GSTD13,SBW09} and have more recently been used for device simulations in \cite{ARPVA24,SDM23}.

Three structural features distinguish \eqref{2.mass}--\eqref{2.neuQ} from the bipolar drift--diffusion model for $(n,p)$ or complicate the analysis. First, in the two-species model, the quadratic drift term can be reduced to a linear one by exploiting a monotonicity property. This trick is not available for more than two species. Second, there is a mismatch of the boundary conditions for $(n,p)$ and $Q$, since test functions for the equation for $Q$ are not admissible for the equations for $n$ and $p$, and vice versa, which leads to boundary terms that cannot be controlled. Third, because of the mixed Dirichlet--Neumann boundary conditions, full elliptic regularity $V\in H^2(\Omega)$ generally cannot be expected. Indeed, for Lipschitz boundaries, only the regularity $V\in W^{1,r_0}(\Omega)$ for some $r_0>2$ holds \cite{Gro89}. Under further physically not too restrictive conditions on $\Gamma_D$ and $\Gamma_N$, this regularity can be improved to $V\in W^{1,r}(\Omega)$ for some $r>3$. It is known from the counterexample in \cite{Sha68} that $r\ge 4$ cannot be expected, even if the domain and the data are smooth.

To overcome these difficulties, we have used in \cite{JJZ23} the following tools. First, as known in semiconductor drift--diffusion theory, we can derive a priori estimates from the (Helmholtz) free energy
\begin{align}\label{2.H}
  H &= \int_\Omega\bigg\{n\bigg(\log\frac{n}{n_D}-1\bigg)
  + p\bigg(\log\frac{p}{p_D}-1\bigg)
  + Q\bigg(\log\frac{Q}{Q_D}-1\bigg)\bigg\}dx \\
  &\phantom{xx}+ \frac12\int_\Omega|\na(V-V_D)|^2 dx, \nonumber 
\end{align}
consisting of the sum of the internal energies of the three species and the electric energy. The quantity $Q_D:=\exp(-V_D)$ is the thermal-equilibrium vacancy density. This choice makes the contribution of the equation for $Q$ cancel with the corresponding term of the electric energy. A formal computation gives the free energy inequality
\begin{align}\label{2.ed}
  \frac{dH}{dt} + \frac12\int_\Omega
  \big(\big|2\na\sqrt{n}-\sqrt{n}\na V\big|^2
  + \big|2\na\sqrt{p}+\sqrt{p}\na V\big|^2
  + \big|2\na\sqrt{Q}+\sqrt{Q}\na V\big|^2\big)dx \le C,
\end{align}
where $C>0$ depends on the boundary data. It follows from the bounds for $n$ in $L^\infty(0,T;L^1(\Omega))$ (mass control) and $\na V$ in $L^\infty(0,T;L^2(\Omega))$ (electric energy bound) that $\sqrt{n}\na V$ is bounded in $L^\infty(0,T;L^1(\Omega))$. This shows that the (square root of the) Fisher information $\na\sqrt{n} = \frac12(2\na\sqrt{n}-\sqrt{n}\na V) + \frac12\sqrt{n}\na V$ is bounded in $L^2(0,T;L^1(\Omega))$. The current density $J_n = \sqrt{n}(2\na\sqrt{n}-\sqrt{n}\na V)$ is then defined in $L^2(0,T;L^1(\Omega))$. However, because of low regularity, the difficulty is the identification of the weak limit of an approximate sequence of $2\na\sqrt{n}-\sqrt{n}\na V$. 

Another possibility is to expand the squares in \eqref{2.ed}, which produces an $L^2(\Omega)$ bound for $|\na\sqrt{u}|^2$ for $u=n,p,Q$ with the correct sign, the terms $u|\na V|^2$, and the mixed terms
\begin{align*}
  -\int_\Omega\na(n-p)\cdot\na Vdx + \int_\Omega \na Q\cdot\na V dx.
\end{align*}
The first integral can be controlled by using the Poisson equation, while the last integral cannot be treated in the same way. Indeed, an integration by parts yields the boundary integral $\int_{\Gamma_D}Q\na V\cdot\nu ds$, which cannot be estimated, since no information on $\na V\cdot\nu$ on $\Gamma_D$ is available. These issues can be overcome by working with local estimates. Let $\xi_\delta$ be a smooth cutoff with $\xi_\delta=1$ in $\Omega_\delta\subset\Omega$ away from the boundary and $\xi_\delta=0$ outside $\Omega_{\delta/2}$, where $\delta>0$. Then the mixed term becomes $\int_\Omega\na(n-p-Q)\cdot\na V\xi_\delta^2dx$, which can be integrated by parts without boundary contributions. This yields local Fisher-information bounds for $\na\sqrt{u}$ in $L^2(\Omega_\delta)$ and bounds for $\pa_t u$ in some $L^1(0,T;W^{1,1}(\Omega_\delta)')$ with $u=n,p,Q$.

We conclude from the Aubin--Lions lemma that a subsequence of some approximate densities converges strongly in $L^r(\Omega_\delta\times(0,T))$ for some $r>1$, for any fixed $\delta>0$. The $L\log L(\Omega)$ bound from the free energy inequality \eqref{2.ed} and the de la Vall\'ee--Poussin theorem show that the densities are uniformly integrable in $\Omega_T:=\Omega\times(0,T)$. Then a Cantor diagonal argument over $\delta\to 0$ upgrades the local strong convergence to strong convergence in $L^1(\Omega_T)$. 

To make these arguments rigorous, we need to approximate equations \eqref{2.mass}--\eqref{2.flux} in a suitable way by, for instance, truncating the drift term as $T_k(u)\na V$, where $u=n,p,Q$ and $T_k(s)=\max\{0,\min\{k,s\}\}$ for $s\in \R$ and $k\ge 1$; we refer to \cite[Sec.\ 2]{JJZ23} for details. The following result was proved.

\begin{theorem}[Global existence \cite{JJZ23}]\label{thm.linex}
Let $d\le 3$. Under suitable assumptions on the data, there exists a weak solution $(n,p,Q,V)$ to \eqref{2.mass}--\eqref{2.neuQ} such that $n$, $p$, $Q\ge 0$ a.e.\ in $\Omega_T$ and 
\begin{align*}
  & \sqrt{n},\sqrt{p},\sqrt{Q}\in L^\infty(0,T;L^2(\Omega))
  \cap L^2(0,T;W^{1,1}(\Omega)), \\
  & V\in L^\infty(0,T;H^1(\Omega)), \quad
  \pa_t n,\pa_t p,\pa_t Q\in L^1(0,T;X'),
\end{align*}
where $X'$ is the dual of a suitable Sobolev space. 
\end{theorem}

The current densities are understood in the sense of $J_n=\sqrt{n}(2\na\sqrt{n}-\sqrt{n}\na V)\in L^2(0,T;L^1(\Omega))$ and analogously for $J_p$, $J_Q$. The regularity is rather low, which is the price for the mixed boundary conditions in arbitrary space dimensions. Still, in two space dimensions, the regularity can be improved, thanks to the elliptic regularity of Gr\"oger \cite{Gro89}: There exists $r_0>2$ such that 
\begin{align*}
  \|\na V\|_{L^{r_0}(\Omega)} 
  \le C(1+\|n-p-Q+A\|_{L^{2r_0/(r_0+2)}(\Omega)}).
\end{align*}
Using $n-n_D$ as a test function in the weak formulation of \eqref{2.mass} for $n$ and combining this result with H\"older's inequality and a logarithmic Gagliardo--Nirenberg inequality \cite{BHN94} gives, for every $\delta>0$,
\begin{align*}
  \bigg|\int_\Omega n\na V\cdot\na ndx\bigg|  
  \le \delta\|\na n\|_{L^2(\Omega)}^{1+(3d-2)/(d+2)} + C(\delta),
\end{align*}
where $C(\delta)>0$ depends on the $L\log L(\Omega)$ norms of $n$, $p$, $Q$. The exponent is not larger than two if and only if $d\le 2$. In this case, the term can be absorbed into the diffusion term $\|\na n\|_{L^2(\Omega)}^2$, whereas for $d\ge 3$ the absorption fails. Thus, for $d\le 2$, we can control the drift term (similarly for $p$ and $Q$), which yields an $L^2(\Omega)$ bound for the densities. The integrability can be upgraded by an Alikakos-type iteration \cite{Ali79}: Use $n^{q-1}-n_D^{q-1}$ as a test function, derive an $L^q(\Omega_T)$ estimate uniformly in $q$, and pass to the limit $q\to\infty$. This yields in the limit an $L^\infty(\Omega_T)$ bound for the densities, but only on finite time intervals $(0,T)$. To obtain a bound uniform in time, we work with the test function $e^t\max\{0,n-M\}^{q-1}$ for large $M$. The exponential factor produces the zeroth-order term needed for a time-uniform Gronwall argument, and the shift by $M$ takes care of the Dirichlet data. We summarize:

\begin{theorem}[Uniform $L^\infty(\Omega)$ bounds \cite{JJZ23}]
Let $d\le 2$ and $n_I$, $p_I$, $Q_I\in L^\infty(\Omega)$. Then, under suitable assumptions on the data, the weak solution constructed in Theorem \ref{thm.linex} satisfies
\begin{align*}
  \|n(t)\|_{L^\infty(\Omega)} + \|p(t)\|_{L^\infty(\Omega)}
  + \|Q(t)\|_{L^\infty(\Omega)} \le C\quad\mbox{for a.e.\ }t>0,
\end{align*}
for some constant $C>0$ independent of time. 
\end{theorem}


\section{Degenerate diffusion}\label{sec.deg}

Generally, the electron flux is given by $J_n = n\na\phi_n$, where $\phi_n$ is the chemical potential, which is related to the electron density via $n=F_{1/2}(\phi_n+V)$, where $F_{1/2}$ is the Fermi--Dirac integral
\begin{align*}
  F_{1/2}(z) = \frac{2}{\sqrt\pi}\int_0^\infty
  \frac{\sqrt{y}}{1+e^{y-z}}dy.  
\end{align*}
The linear fluxes of the previous section are derived in the low-density regime, where $F_{1/2}(z)\sim e ^z$ as $z\to-\infty$ such that asymptotically, $\phi_n=\log n-V$ and $J_n = \na n-n\na V$. For large densities, however, this approximation breaks down and we have instead $F_{1/2}(z)\sim z^{3/2}$ as $z\to\infty$. Then the electron flux becomes $J_n = n\na n^{2/3}-n\na V = \frac{2}{5}\na n^{5/3}-n\na V$; see \cite{Jue96} for a rigorous justification. This motivates the use of the degenerate diffusion term $\na n^{\alpha_n}$, where $\alpha_n>1$. Accordingly, the current densities \eqref{2.flux} change to 
\begin{align}\label{3.flux}
  J_n = \na n^{\alpha_n}-n\na V, \quad
  J_p = -(\na p^{\alpha_p}+p\na V), \quad
  J_Q = -(\na Q^{\alpha_Q}+Q\na V).
\end{align}
Although the degeneracy complicates the mathematical analysis, we expect a gain in regularity. To quantify this gain, we allow for general exponents larger than one. We report in the following on the results of \cite{HJP25}.

The Boltzmann entropy can no longer be used; instead, we introduce the internal energies
\begin{align*}
  h_n(n) = \frac{n(n^{\alpha_n-1}-n_D^{\alpha_n-1})}{\alpha_n-1}, \quad
  h_p(p) = \frac{p(p^{\alpha_p-1}-p_D^{\alpha_p-1})}{\alpha_p-1}, \quad
  h_Q(Q) = \frac{Q^{\alpha_Q}}{\alpha_Q-1}.
\end{align*} 
Then, with the corresponding free energy
\begin{align*}
  H = \int_\Omega\big(h_n(n)+h_p(p)+h_Q(Q)+QV_D\big)dx
  + \frac12\int_\Omega|\na(V-V_D)|^2 dx,
\end{align*}
we compute formally the free energy inequality:
\begin{align}\label{3.ed} 
  \frac{dH}{dt} + \int_\Omega\bigg(\frac{|J_n|^2}{n}
  + \frac{|J_p|^2}{p} + \frac{|J_Q|^2}{Q}\bigg)dx
  \le C,
\end{align}
where $C>0$ depends on the boundary data. This yields a bound for $n$ in $L^\infty(0,T;L^{\alpha_n}(\Omega))$ rather than only in the $L\log L(\Omega)$ norm. The decisive improvement is the following gradient bound (we only present it for the electron density): 
\begin{align*}
  \|\na n^{\alpha_n-1/2}\|_{L^2(\Omega)}
  &= \frac{\alpha_n-1/2}{\alpha_n}\bigg\|\frac{J_n}{\sqrt{n}}
  + \sqrt{n}\na V\bigg\|_{L^2(\Omega)} \\
  &\le C\bigg\|\frac{J_n}{\sqrt{n}}\bigg\|_{L^2(\Omega)}
  + C\|\sqrt{n}\|_{L^6(\Omega)}\|\na V\|_{L^3(\Omega)}.
\end{align*}
The first term is bounded by \eqref{3.ed}, while for the second term, we use the Gagliardo--Nirenberg inequality for some $\theta_1\in(0,1)$, together with the $L^{\alpha_n}(\Omega)$ bound for $n$ (assuming that $\alpha_n\le 3$),
\begin{align*}
  \|\sqrt{n}\|_{L^6(\Omega)} 
  = \|n^{\alpha_n-1/2}\|_{L^{3/(\alpha_n-1/2)}(\Omega)}^{1/(2\alpha_n-1)}
  \le C\|\na n^{\alpha_n-1/2}\|_{L^2(\Omega)}^{\theta_1/(2\alpha_n-1)}+C.
\end{align*}
For the potential, we use an improved regularity result for elliptic equations with mixed boundary conditions: It holds that $V\in W^{1,r}(\Omega)$ for some $r>3$ under suitable conditions on $\Gamma_D$ and $\Gamma_N$ \cite{DKR15}. In fact, $r=3$ is sufficient for the following argument:
\begin{align*}
  \|\na V\|_{L^3(\Omega)}\le C\|n-p-Q+A\|_{L^{3/2}(\Omega)}+C.
\end{align*}
Again by the Gagliardo--Nirenberg inequality for some $\theta_2\in(0,1)$, the densities on the right-hand side can be estimated according to 
\begin{align*}
  \|n\|_{L^{3/2}(\Omega)} 
  \le C\|\na n^{\alpha_n-1/2}\|_{L^2(\Omega)}^{\theta_2/(\alpha_n-1/2)} 
  + C.
\end{align*}
Putting these estimations together, it follows that
\begin{align*}
  \|\na n^{\alpha_n-1/2}\|_{L^6(\Omega)} 
  \le C\|\na n^{\alpha_n-1/2}\|_{L^2(\Omega)}^{
  (\theta_1+2\theta_2)/(2\alpha_n-1)} + C. 
\end{align*}
Observe that the exponents $\theta_1$ and $\theta_2$ depend on $\alpha_n$. The right-hand side can be absorbed into the left-hand side if and only if the exponent is smaller than one, which holds if and only if $\alpha_n>6/5$. Thus, $\na n^{\alpha_n-1/2}$ lies in $L^2(\Omega)$, which is better than the bound for $\na\sqrt{n}$ of the previous section, since $\alpha_n>1$ and the latter bound was only local.

We have proved that $n\in L^\infty(0,T;L^{\alpha_n}(\Omega))$ and $n^{\alpha_n-1/2}\in L^2(0,T;H^1(\Omega))$. Then the arguments in \cite[Sec.\ 2]{JV24} provide a bound for $n$ in $L^2(0,T;W^{1,\alpha_n}(\Omega))$ if $6/5<\alpha_n\le 2$. This gives an estimate for $\pa_t n$ in $L^2(0,T;X')$, where $X$ is some space of the type $W^{1,\beta}(\Omega)$ with $\beta>0$ sufficiently large. Then, up to a suitable approximation, the following result follows.

\begin{theorem}[Global existence \cite{JV24}]\label{thm.degex}
Let $d\le 3$ and $6/5<\alpha_n,\alpha_p,\alpha_Q\le 2$. Under suitable assumptions on the data, there exists a weak solution $(n,p,Q,V)$ to \eqref{2.mass}, \eqref{2.V}--\eqref{2.neuQ}, \eqref{3.flux} such that $n$, $p$, $Q\ge 0$ a.e.\ in $\Omega_T$ and 
\begin{align*}
  & n^{\alpha_n},p^{\alpha_p},Q^{\alpha_Q}\in 
  L^\infty(0,T;L^1(\Omega))\cap L^2(0,T;H^1(\Omega)), \\
  & V\in L^\infty(0,T;H^1(\Omega))\cap L^2(0,T;W^{1,3}(\Omega)),
  \quad
  \pa_t n,\pa_t p,\pa_t Q\in L^2(0,T;X'),
\end{align*}
where $X$ is some Sobolev space.
\end{theorem}

The fluxes $J_n$, $J_p$, $J_Q$ are defined in $L^2(0,T;L^{3/2}(\Omega))$. The upper bound $\alpha_u\le 2$ enters when deriving $W^{1,\alpha_u}(\Omega)$ estimates for $u=n,p,Q$. It is essentially optimal, since solutions to the porous-medium equation with exponent $\alpha$ in the whole space possess the optimal regularity $L^\alpha(0,T;W^{1,\alpha}(\R^3))$ only under the condition $\alpha\le 2$ \cite{Ges21}.

Compared to the linear diffusion case, we are now able to prove the boundedness of the solutions in three space dimensions. Here, we need the full elliptic regularity provided by \cite{DKR15}, $V\in W^{1,r}(\Omega)$ for some $r>3$. 

\begin{theorem}[$L^\infty(\Omega)$ bounds \cite{JV24}]
Let $d\le 3$, $n_I$, $p_I$, $Q_I\in L^\infty(\Omega)$, and $\alpha_u>\alpha^*:=(11+\sqrt{37})/14\approx 1.22$ for $u=n,p,Q$. Then, under suitable assumptions on the data, the weak solution constructed in Theorem \ref{thm.degex} satisfies, for some constant $C(T)>0$,
\begin{align*}
  \|n(t)\|_{L^\infty(\Omega)} + \|p(t)\|_{L^\infty(\Omega)}
  + \|Q(t)\|_{L^\infty(\Omega)} \le C(T)\quad\mbox{for }0<t<T.
\end{align*}
\end{theorem}

The proof consists of several steps. The first and most delicate step is to prove a bound for $n$ in $L^\infty(0,T;L^{\alpha}(\Omega))$ with $\alpha=3/2$. If $\alpha_n\ge 3/2$, this follows from the free energy inequality. If not, we use $n^{\gamma}-n_D^{\gamma}$ for suitable $\gamma > 0$ as a test function in the weak formulation of \eqref{2.mass} with flux \eqref{3.flux}:
\begin{align*}
  \frac{1}{\gamma+1}&\frac{d}{dt}\int_\Omega n^{\gamma+1}dx
  + \frac{4\alpha_n\gamma}{(\alpha_n+\gamma)^2}\int_\Omega
  |\na n^{(\alpha_n+\gamma)/2}|^2 dx \\
  &\le C\|n^{(\gamma-\alpha_n+2)/2}\|_{L^6(\Omega)}
  \|\na V\|_{L^3(\Omega)}\|\na n^{(\alpha_n+\gamma)/2}\|_{L^2(\Omega)}
  + C.
\end{align*}  
Assume inductively that $n\in L^\infty(0,T;L^{\gamma_m+1}(\Omega))$, starting from $\gamma_0=\alpha_n-1$. We estimate the first factor of the term on the right-hand side by the Gagliardo--Nirenberg inequality, use the $W^{1,3}(\Omega)$ bound for $\na V$, and apply Young's inequality:
\begin{align*}
  \frac{1}{\gamma+1}&\frac{d}{dt}\int_\Omega n^{\gamma+1}dx
  + \frac{4\alpha_n\gamma}{(\alpha_n+\gamma)^2}\int_\Omega
  |\na n^{(\alpha_n+\gamma)/2}|^2 dx \\
  &\le C\big(\|\na V\|_{L^3(\Omega)}\big) 
  + \frac{2\alpha_n\gamma}{(\alpha_n+\gamma)^2}
  \|\na n^{(\alpha_n+\gamma)/2}\|_{L^2(\Omega)}^{r(\gamma,\gamma_m)}
\end{align*}
for some $r(\gamma,\gamma_m)>1$. The last term can be absorbed into the left-hand side if $r(\gamma,\gamma_m)=2$, which is equivalent to
\begin{align*}
  \gamma_{m+1} := \gamma = \frac{21\alpha_n^2-35\alpha_n+12}{9-6\alpha_n}
  + \frac{\gamma_m}{3}.
\end{align*}
The iteration reaches the target $\gamma_m+1=3/2$ if and only if $\alpha_n>\alpha^*$. 

The second step is the proof of a bound for $n$ in $L^\infty(0,T;L^{\gamma+1}(\Omega))$ for every $\gamma<\infty$. Repeating the previous computation leads to
\begin{align*}
  \frac{1}{\gamma+1}\frac{d}{dt}\int_\Omega n^{\gamma+1}dx
  + \frac{4\alpha_n\gamma}{(\alpha_n+\gamma)^2}\int_\Omega
  |\na n^{(\alpha_n+\gamma)/2}|^2 dx
  \le C + C\|\na n^{(\alpha_n+\gamma)/2}\|_{L^2(\Omega)}^{s},
\end{align*}
where $s = 2(3\gamma-\alpha_n+3)/(2\alpha_n+3\gamma)<2$. (Observe that $s<2$ because of $\alpha_n>1$, whereas $\alpha_n=1$ would give $s=2$, and the absorption would fail.) Young's inequality gives a bound for every $\gamma<\infty$, but one that diverges as $\gamma\to\infty$. 

Finally, the third step is an Alikakos-type iteration and here, the elliptic regularity $V\in W^{1,r}(\Omega)$ with $r>3$ is indispensable. Exploiting this improved regularity and estimating as before, we arrive at
\begin{align*}
  \|n\|_{L^\infty(0,T;L^{\gamma+1}(\Omega))}^{\gamma+1}
  \le C(n_I) + C\gamma^\beta
  \big(1 + \|n\|_{L^\infty(0,T;L^{(\alpha_n+\gamma)/2}(\Omega))}^{
  \alpha_n+\gamma}\big)
\end{align*}
for some $\beta>0$. In the classical Alikakos method \cite{Ali79}, we have $\alpha_n=1$ and the exponents are halved in each step, which compensates the factor $C\gamma^\beta$. In the present case they are not. Nevertheless, the exponents $\gamma_m$ grow geometrically with $m$, which is the key to the argument, as this growth compensates for the factor $C\gamma^\beta$. More precisely, setting $\gamma_m:=\gamma+1$ and $\gamma_{m-1}:=(\alpha_n+\gamma)/2$, we find that $\gamma_m=2^m(\gamma_0+1-\alpha_n)+\alpha_n-1$ and eventually
\begin{align*}
  \|n\|_{L^\infty(0,T;L^{\gamma_m}(\Omega))}
  \le C^{(2^{m+1}-m-2)/\gamma_m}C(n_I)^{2^m/\gamma_m}.
\end{align*}
Both exponents are bounded in $m$, and the limit $m\to\infty$ gives the $L^\infty(\Omega)$ bound. 


\section{Fermi--Dirac and Blakemore statistics}\label{sec.fdb}

The previous two sections treat two opposite regimes: low densities and high densities. The physically correct relation is given by Fermi--Dirac statistics, which interpolates between the two. We review the results of \cite{HJP25}. The relations $n=F_{1/2}(\phi_n+V)$ and $p=F_{1/2}(\phi_p-V)$ yield the fluxes
\begin{align}\label{4.flux}
  J_n = n\na F_{1/2}^{-1}(n) - n\na V, \quad
  J_p = -\big(p\na F_{1/2}^{-1}(p)+p\na V\big).
\end{align}
The oxygen vacancies cannot accumulate beyond the number of available lattice sites, so Fermi--Dirac statistics would not be appropriate, and we use Blakemore statistics $Q=F_{-1}(\phi_Q-V)$ with $F_{-1}(z)=(1+e^{-z})^{-1}\le 1$ instead:
\begin{align}\label{4.fluxQ}
  J_Q = -\big(Q\na F_{-1}^{-1}(Q)+Q\na V\big).
\end{align} 
The analysis rests on sharp two-sided bounds for the Fermi--Dirac integral, giving 
\begin{align*}
  n\na F_{1/2}^{-1}(n) \sim n(n^{-1}+n^{-1/3})\na n
  = \na\bigg(n+\frac35 n^{5/3}\bigg).
\end{align*}
Thus, the Fermi--Dirac model contains both low and high density regimes. The linear diffusion $\na n$ ensures full parabolicity, while the degenerate diffusion $\na n^{5/3}$ provides higher regularity. However, the Blakemore statistics brings a new difficulty: The vacancy diffusion $Q\na F_{-1}^{-1}(Q) = -\na\log(1-Q)$ is singular at the saturation value $Q=1$; we describe below our strategy to overcome this issue. 

The existence analysis relies again on the free energy inequality. Set
\begin{align*}
  h(u) = \int_{F_{1/2}(0)}^u F_{1/2}^{-1}(y)dy\quad\mbox{with }u=n,p,
  \quad g(Q) = \int_{F_{-1}(0)}^Q F_{-1}^{-1}(y)dy
\end{align*}
and the relative energy density $h(u|u_D) = h(u)-h(u_D)-h'(u_D)(u-u_D)$. The free energy is then defined by
\begin{align*}
  H = \int_\Omega\big(h(n|n_D) + h(p|p_D) + g(Q)+QV_D\big)dx
  + \frac12\int_\Omega|\na(V-V_D)|^2 dx,
\end{align*}
and the free energy inequality is computed as
\begin{align*}
  \frac{dH}{dt} + \frac12\int_\Omega\big(n|\na(h'(n)-V)|^2
  + p|\na(h'(p)+V)|^2 + Q|\na(g'(Q)+V)|^2\big)dx \le C,
\end{align*}
where $C>0$ depends on the boundary data. Then $n$ is bounded in $L^\infty(0,T;L^{5/3}(\Omega))$ and the dissipation controls $\sqrt{n}\na h'(n)$ in $L^2(0,T;L^{5/4}(\Omega))$. This does not give a meaning to the diffusion flux $n\na h'(n)=\sqrt{n}(\sqrt{n}\na h'(n))$, since $\sqrt{n}$ is bounded in $L^\infty(0,T;L^{10/3}(\Omega))$ and $3/10+4/5>1$. The remedy is the iteration of the previous section. 

Indeed, starting with $\sqrt{n}\in L^{14/3}(0,T;L^{\gamma_m}(\Omega))$ for some $\gamma_m\ge 1$, the iteration leads to a bound for $\sqrt{n}$ in $L^{14/3}(0,T;L^{\gamma_{m+1}}(\Omega))$, where $\gamma_{m+1}^{-1} = \frac37(\gamma_m^{-1}+\frac16)$. The limit becomes $\gamma^*=8$ (in three space dimensions). Since each step costs a factor of the embedding constant, the recursion may be performed only finitely often, so we obtain $\gamma<8$, but $\gamma$ can be close to the upper bound. It turns out that $\sqrt{n}\na h'(n)$ is bounded in $L^2(0,T;L^{2\gamma/(\gamma+2)}(\Omega))$, and since $2\gamma/(\gamma+2)$ is smaller than but close to $\frac85$ and $3/10+5/8<1$, the flux $n\na h'(n)$ can be bounded in some space $L^q(\Omega_T)$ with $q>1$. In particular, we can prove a uniform bound for $\na n$ in some $L^q(\Omega_T)$ and a bound for $\pa_t n$, which enables the use of the Aubin--Lions lemma for an approximate sequence of solutions. 

The remaining difficulty is the passage to the limit in the vacancy equation. Let $L(z)=-\log(1-z)$ for $0\le z<1$, so that $Q\na g'(Q)=\na L(Q)$. The dissipation gives $\na L(Q)\in L^2(\Omega_T)$ such that, together with the conservation of the vacancy mass, a nonlinear version of the Poincar\'e--Wirtinger inequality \cite[Lemma 22]{HJP25} yields an $L^2(0,T;H^1(\Omega))$ bound for $L(Q)$ (here, we need $Q_I<1$ in $\Omega$). Thus, if $(Q_k)$ is an approximating sequence and $L_k$ is converging to $L$ locally uniformly on $[0,1)$, $L_k(Q_k)\rightharpoonup L^*$ weakly in $L^2(\Omega_T)$ as $k\to\infty$. We need to identify $L^*=L(Q)$, where $Q$ is the strong limit of $Q_k$ (by the Aubin--Lions lemma). This cannot be done by continuity, because $L$ is unbounded. The idea is to apply a Minty argument, which uses only the monotonicity of $L$. Since $Q$ may equal one on a set of measure zero only, we compare with the shifted function $Q_{\eta,\psi} = (1-\eta\psi)Q + \eta\psi$, where $0<\eta<1$ and $\psi:\Omega_T\to[0,1]$ is a smooth function. Then $L(Q_{\eta,\psi})$ is square integrable and monotonicity gives
\begin{align*}
  0 &\le \frac{1}{\eta}\int_0^T\int_\Omega
  \big(L_k(Q_{\eta,\psi})-L_k(Q_k)\big)(Q_{\eta,\psi}-Q_k)dxdt \\
  &\to \int_0^T\int_\Omega(L(Q)-L^*)(1-Q)\psi dxdt
  \quad\mbox{as }k\to\infty\mbox{ and }\eta\to 0.
\end{align*} 
and the reverse inequality follows from the monotone convergence of $L$ and Fatou's lemma. Since $\psi$ is arbitrary, $(L(Q)-L^*)(1-Q)=0$ and $Q<1$ a.e.\ implies that $L^*=L(Q)$. We obtain the following result.

\begin{theorem}[Global existence \cite{HJP25}]
Let $d\le 3$. Under suitable assumptions on the data, there exists a weak solution $(n,p,Q,V)$ to \eqref{2.mass}, \eqref{2.V}--\eqref{2.neuQ}, \eqref{4.flux}, and \eqref{4.fluxQ} such that $n$, $p\ge 0$, $0\le Q<1$ a.e.\ in $\Omega_T$,
\begin{align*}
  & n,p\in L^\infty(0,T;L^{5/3}(\Omega))\cap L^2(0,T;W^{1,q}(\Omega)), 
  \quad Q\in L^2(0,T;H^1(\Omega)), \\
  & n\na h'(n),p\na h'(p)\in L^2(0,T;L^{5/4}(\Omega)), \
  Q\na g'(Q)\in L^2(\Omega_T), \ V\in L^\infty(0,T;H^1(\Omega)),
\end{align*}
and $\pa_t n$, $\pa_t p$, $\pa_t Q\in L^1(0,T;X')$ for some Sobolev space $X$, where $q<8/5$ if $d=3$, $q<2$ if $d=2$, $q=2$ if $d=1$.
\end{theorem}

The boundedness of the electron and hole densities follows the strategy of the previous section. Using the test function $n^\gamma-n_D^\gamma$, the difficult part is again the estimation of the drift term. Using the H\"older and Gagliardo--Nirenberg inequalities, we find after some computations that 
\begin{align*}
  \|n\|_{L^\infty(0,T;L^{\gamma+1}(\Omega))}^{\gamma+1}
  \le C(n_I) + C\gamma + C(\gamma+1)^\beta 
  \|n\|_{L^\infty(0,T;L^{(3\gamma+5)/6}(\Omega))}^{(3\gamma+5)/3},
\end{align*}
where $\beta>0$. Setting $\gamma_m:=\gamma+1$ and $\gamma_{m-1}:=\frac16(3\gamma+5)$ gives $\gamma_m = 2^m(\gamma_0-\frac23)+\frac23$, and we can proceed as in the previous section to pass to the limit $m\to\infty$ and to conclude the boundedness of $n$ (and similarly of $p$). 

Interestingly, the physically most complete model is also the mathematically most satisfactory one. Fermi--Dirac statistics provides the linear diffusion needed near vacuum {\em and} the porous-medium diffusion needed for the three-dimensional estimates. Blakemore statistics provides an $L^\infty(\Omega)$ bound for the vacancies for free. The arguments can be extended to systems with an arbitrary number of species, some governed by Fermi--Dirac and some by Blakemore statistics. Related results for perovskite solar cells were obtained in \cite{AGL25}. 


\section{Scharfetter--Gummel finite-volume scheme}\label{sec.fvm}

We turn to the numerical analysis of the three-species model with linear diffusion, following \cite{JSX26}. The equations are convection dominated, since the electric field is generally large in applications, so that standard discretizations may produce spurious oscillations. The natural remedy in semiconductor simulations is the Scharfetter--Gummel flux \cite{SG69}, which balances drift and diffusion at the discrete level. 

Let $\mathcal{T}$ be a triangulation of the domain $\Omega$ consisting of control volumes (or cells) $K\in\mathcal{T}$, $(n_K)$, $(p_K)$, $(Q_K)$, $(V_K)$ be the cellwise constant approximations of $n$, $p$, $Q$, $V$, respectively, in each cell $K$, and let $\sigma=K|L$ be an edge or face between two cells $K$ and $L$. The Scharfetter--Gummel discretization of the electron flux $J_n$ through $\sigma=K|L$ is defined by 
\begin{align}\label{5.F}
  \mathcal{F}_{K,\sigma}[n,-V] = \tau_\sigma\big(B(V_L-V_K)n_L
  - B(-(V_L-V_K))n_K\big),
\end{align}
where $B(s)=s/(\exp(s)-1)$ for $s\neq 0$, $B(0)=1$ is the Bernoulli function and $\tau_\sigma=m(\sigma)/d_{KL}$ is the transmissibility coefficient. Here $m(\sigma)$ is the size of $\sigma$ and $d_{KL}$ is a measure for the ``distance'' between $K$ and $L$ (for details, see \cite{JSX26}). The scheme was originally proposed for semiconductor simulations \cite{SG69} and later adapted to finite-volume approximations \cite{Bes12}. 

The convergence analysis of Scharfetter--Gummel schemes is substantially more challenging than that of conventional finite-volume methods when nonlinear drift terms are present. This difficulty primarily arises from the exponential dependence of the Bernoulli function on discrete potential differences, which makes the control of numerical fluxes particularly sensitive to the regularity of the drift potential. Although the standard entropy dissipation associated with the Scharfetter--Gummel scheme is nonnegative, it does not directly yield coercive bounds on discrete square-root density gradients (see the discussion after \eqref{2.ed}) required to establish compactness. 

The analysis in \cite{SS22} assumes Lipschitz regularity of the interaction potential, whereas \cite{CHM26} relies on uniform bounds for the discrete densities and the resulting control of the Poisson potential. In \cite{JLS26}, an upwind formulation of generalized Scharfetter--Gummel fluxes instead reveals entropy structures for nonlocal cross-diffusion systems. Our strategy is different, as explained in the following.

In the continuous setting of Section \ref{sec.lin}, we derived a uniform bound for $\na\sqrt{n}$ in $L^1(\Omega)$ and, away from the boundary, a local bound in $L_{\rm loc}^1(\Omega)$. On the discrete level, we wish to follow the same strategy. However, a discrete analogue for the coercive square structure $|2\na\sqrt{n}-\sqrt{n}\na V|^2$ is not directly available. Indeed, the energy dissipation from the standard Scharfetter--Gummel discretization reads as
\begin{align}\label{5.D}
  \mathcal{D}_{K,\sigma}[n,-V] = \tau_\sigma\widetilde{n}_\sigma
  \big((\log n_L-\log n_K)-(V_L-V_K)\big)^2,
\end{align}
where $\widetilde{n}_\sigma = a_1 n_K+a_2n_L\ge 0$ with $a_1+a_2=1$ is a convex combination of $n_K$ and $n_L$ with weights $a_1$, $a_2>0$ built from the Bernoulli function. This expression is nonnegative, but it is not coercive with respect to $\sqrt{n_K}-\sqrt{n_L}$. The idea of \cite{JSX26} is to derive a refined dissipation structure for the Scharfetter--Gummel flux. More precisely, we rewrite the Scharfetter--Gummel flux in the upwind form 
\begin{align*}
  \mathcal{F}_{K,\sigma}[n,-V] = \tau_\sigma B_{LK}(n_L-n_K)
  - \tau_\sigma\widehat{n}_\sigma(V_L-V_K),
\end{align*}
where $B_{LK} = B(|V_L-V_K|)$ and the upwind edge value is defined by $\widehat{n}_\sigma = n_L$ if $V_L-V_K\ge 0$ and $\widehat{n}_\sigma = n_K$ if $V_L-V_K<0$. Then the energy dissipation can be estimated according to
\begin{align*}
  \mathcal{D}_{K,\sigma}&[n,-V] = \tau_\sigma\big(B_{LK}(n_L-n_K)
  - \widehat{n}_\sigma(V_L-V_K)\big)
  \big((\log n_L-\log n_K)-(V_L-V_K)\big) \\
  &\ge 4\tau_\sigma B_{LK}|\sqrt{n_L}-\sqrt{n_K}|^2
  + \frac{\tau_\sigma}{2}\widehat{n}_\sigma|V_L-V_K|^2
  + 2\tau_\sigma(n_L-n_K)(V_L-V_K).
\end{align*}
This reveals the (discrete) square-root density gradient $\sqrt{n_L}-\sqrt{n_K}$, but the Bernoulli factor $B_{LK}$ degenerates when the potential difference becomes large. We overcome this issue by deriving two complementary coercivity estimates:
\begin{align}\label{5.est1}
  \tau_\sigma|\sqrt{n_L}-\sqrt{n_K}|^2
  &\le C\big(\mathcal{D}_{K,\sigma}[n,-V]
  - \mathcal{X}_{K,\sigma}[n,-V]\big), \\
  m(\sigma)|\sqrt{n_L}-\sqrt{n_K}| 
  &\le C\big(\mathcal{D}_{K,\sigma}[n,-V]
  + \tau_\sigma|V_L-V_K|^2\big) + C(\sigma,n_K,n_L),
  \label{5.est2}
\end{align}
where $\mathcal{X}_{K,\sigma}[n,-V] = \tau_\sigma(n_L-n_K)(V_L-V_K)$ and $C(\sigma,n_K,n_L)>0$ is a constant depending linearly on $n_K$ and $n_L$. The first estimate gives a bound for the square-root density gradient but involves the cross term $\mathcal{X}_{K,\sigma}$, while the second estimate is weaker, but free of the cross term. Estimate \eqref{5.est1} is combined with the discrete Poisson equation and a localized argument to obtain interior Fisher-information bounds, while estimate \eqref{5.est2} yields the global $L^1$-control of the square-root density gradients needed for compactness. This dichotomy is the discrete analogue of the dichotomy in Section \ref{sec.lin}: Estimate \eqref{5.est2} plays the role of the global $W^{1,1}(\Omega)$ bound and \eqref{5.est1} that of the local $H^1(\Omega)$ bound obtained after multiplication by the cutoff $\xi_\delta^2$.

The previous arguments only concern the discretization of the flux. To formulate the analytical results, we specify the finite-volume discretization for the approximations $n_K^k$, $p_K^k$, $Q_K^k$, $V_K^k$ of $n$, $p$, $Q$, $V$, respectively, on the cell $K$ at time $k\Delta t$ (where $\Delta t>0$ is the time step size):
\begin{equation}\label{5.fvs} 
\begin{aligned}
  & \frac{m(K)}{\Delta t}(n_K^k-n_K^{k-1})
  = \sum_{\sigma\in\mathcal{E}_K}\mathcal{F}_{K,\sigma}[n^k,-V^k], \\
  & \frac{m(K)}{\Delta t}(p_K^k-p_K^{k-1})
  = \sum_{\sigma\in\mathcal{E}_K}\mathcal{F}_{K,\sigma}[p^k,V^k], \\
  & \frac{m(K)}{\Delta t}(Q_K^k-Q_K^{k-1})
  = \sum_{\sigma\in\mathcal{E}_K}\mathcal{F}_{K,\sigma}[Q^k,V^k], \\
  & \sum_{\sigma=K|L\in\mathcal{E}_K}\tau_\sigma(V_L^k-V_K^k)
  = m(K)(n_K^k-p_K^k-Q_K^k+A_K),
\end{aligned}
\end{equation}
where $\mathcal{E}_K$ is the set of edges associated to the cell $K$. 

\begin{theorem}[Existence and positivity \cite{JSX26}]
Let $d\le 3$. Under suitable assumptions on the data and the triangulation, there exists a solution $(n^k,p^k,Q^k,V^k)$ to \eqref{5.fvs} (with discrete initial and boundary conditions) satisfying $n_K^k>0$, $p_K^k>0$, $Q_K^k>0$ for $K\in\mathcal{T}$ and $k\ge 1$.
\end{theorem}

The existence statement is proved as in \cite[Prop.\ 1]{Bes12} by writing the scheme as a linear system for $n^k$, given $n^{k-1}$, and by showing that the coefficient matrix is an $M$-matrix, which yields the existence and uniqueness of a solution to this problem. The essential point is the strict positivity, which the Scharfetter--Gummel flux produces by itself. Indeed, suppose that $n^{k-1}\neq 0$ and that the density vanishes in some cell $K_0$, $n_{K_0}^k=0$, for a prescribed potential $V^k$. Then
\begin{align*}
  \frac{m(K_0)}{\Delta t}n_{K_0}^{k-1} 
  + \sum_{\sigma=K_0|L}
  \tau_\sigma B(-(V_{L}^k-V_{K_0}^k))n_{L}^k = 0,
\end{align*}
where $L$ runs through the neighboring cells of $K_0$. This is a sum of nonnegative terms (since $B>0$), so that every term vanishes. In particular, we have $n_{K_0}^{k-1}=0$, and $n^{k-1}$ vanishes in all neighboring cells as well. Propagating this through the connected mesh gives $n^{k-1}\equiv 0$, a contradiction. Thus, $n^k>0$. Thanks to the positivity of the densities, the logarithmic variables $\log n_K$, $\log p_K$, $\log Q_K$ are admissible test functions, and the formal computation of Section \ref{sec.lin} can be carried out on the discrete level without any regularization. 

The discrete solution to \eqref{5.fvs} controls the mass, locally conserves the flux, preserves the positivity of the densities, and dissipates the discrete free energy. Indeed, introduce the discrete free energy
\begin{align*}
  H^k &= \sum_{K\in\mathcal{T}}m(K)\bigg\{
  n_K^k\bigg(\log\frac{n_K^k}{n_{D,K}}-1\bigg)
  + p_K^k\bigg(\log\frac{p_K^k}{p_{D,K}}-1\bigg)
  + Q_K^k\bigg(\log\frac{Q_K^k}{Q_{D,K}}-1\bigg)\bigg\} \\
  &\phantom{xx}
  + \frac12\sum_{\sigma=K|L\in\mathcal{E}_K}
  \tau_\sigma\big((V_L^k-V_{D,L})-(V_K^k-V_{D,K})\big)^2,
\end{align*}
where $Q_{D,K}=\exp(-V_{D,K})$. A computation shows that the energy structure is preserved on the discrete level in the sense
\begin{align*}
  & \frac{1}{\Delta t}(H^k-H^{k-1})
  + \frac12\big(\mathcal{P}[n^k,-V^k] + \mathcal{P}[p^k,V^k]
  + \mathcal{P}[Q^k,V^k]\big) \le C, \\
  & \mbox{where}\quad\mathcal{P}[u,\phi] = \sum_{\sigma=K|L}
  \mathcal{D}_{K,\sigma}[u,\phi],
\end{align*}
and $\mathcal{D}_{K,\sigma}$ is defined in \eqref{5.D}. Here, the constant $C>0$ depends on the discrete $L^1(\Omega)$ norm of the densities (which is bounded by mass conservation) and the Dirichlet boundary data. 

Summing \eqref{5.est2} gives the global bound
\begin{align*}
  \sum_{k=1}^{N}\Delta t\sum_{\sigma}m(\sigma)
  \Big|\sqrt{n_L^k}-\sqrt{n_K^k}\Big| \le C,
\end{align*}
the analogue of $\sqrt{n}$ in $L^1(0,T;W^{1,1}(\Omega))$. As in the continuous case, this is not sufficient for compactness, and we need to localize. We sum \eqref{5.est1} against some cutoff $\xi_\delta^2$ and mirror the continuous arguments of Section \ref{sec.lin}. Compared to the continuous case, we need some mesh regularity to bound the residual term $\tau_\sigma h_K^2/m(K)\le C$ (where $h_K$ is the diameter of the cell $K$). The discrete Aubin--Lions lemma \cite[Theorem 3.4]{GL12}, together with the arguments in \cite[Sec.\ 5.2]{JZ23}, yields local strong convergence in $L^1$. The discrete $L\log L(\Omega)$ bound ensures uniform integrability, allowing for a Cantor diagonal argument to establish global strong convergence in $L^1(\Omega_T)$, following the same approach as in the proof of Theorem \ref{thm.linex}.

\begin{theorem}
Let $d\le 3$ and let $(\mathcal{M}_m)$ be a sequence of admissible meshes whose mesh sizes converge to zero as $m\to\infty$. Under some assumptions on the data, the finite-volume solutions $(n_m,p_m,Q_m,V_m)$ to \eqref{5.fvs} with corresponding initial and boundary conditions and associated to the mesh $\mathcal{M}_m$ converge, up to a subsequence, towards a weak solution $(n,p,Q,V)$ to \eqref{2.mass}--\eqref{2.neuQ} in the sense
\begin{align*}
  n_m\to n,\quad p_m\to p,\quad Q_m\to Q &\quad\mbox{strongly in }
  L^1(\Omega_T), \\
  \na_m\sqrt{n_m}\rightharpoonup\na\sqrt{n}, \quad
  \na_m\sqrt{p_m}\rightharpoonup\na\sqrt{p}, \quad
  \na_m\sqrt{Q_m}\rightharpoonup\na\sqrt{Q} 
  &\quad\mbox{weakly in }L^1(\Omega_T),
\end{align*}
and $V_m\rightharpoonup V$ weakly* in $L^\infty(0,T;H^1(\Omega))$, where $\na_m$ is the discrete gradient defined on the dual mesh associated to $\mathcal{M}_m$.
\end{theorem}

The theorem establishes convergence without a convergence rate, as the limiting solutions lack the regularity required to derive an error estimate. Numerically, the densities converge with approximately first order, as expected for an upwind-type finite-volume scheme; see the analysis in \cite{CVV99} and the numerical experiments in \cite{CCFG21}.


\section{Coupling with electric networks}\label{sec.coupl}

In applications, memristor devices are embedded in an electric circuit, typically containing resistors, inductors, capacitors, and voltage sources. The circuit is described by differential-algebraic equations and coupled to the device through the terminal current and the node potentials, resulting in a system of partial differential-algebraic equations. In modified nodal analysis \cite{BG18}, the network is governed by the equations
\begin{align}\label{6.1}
  & A_CCA_C^T\frac{du}{dt} + A_RRA_R^Tu + A_Li_L + A_Vi_V + I_M[J;u]
  = A_Ii_I, \\ 
  & L\frac{di_L}{dt} = A_L^Tu, \quad  -A_V^Tu = v_V, \label{6.2}
\end{align}
where the network is described by the (reduced) incidence matrices $A_C$, $A_L$, $A_R$, $A_V$, $A_I$, which represent the graph of the electric network, and by the capacitance, inductance, and conductance matrices $C$, $L$, $R$, respectively. The variables are the (vector-valued) node potentials $u$, the currents $i_L$ through inductors, the currents $i_V$ through voltage sources, the given current sources $i_I$, and the given voltage sources $v_V$. Equation \eqref{6.1} follows from Kirchhoff's current law, which states that the sum of currents entering a node is zero. Its terms represent the capacitor, resistor (Ohm's law), inductor, voltage source, and memristor currents, respectively. In Equation \eqref{6.2}, the first relation describes the inductor's voltage--current relationship, while the second one follows from Kirchhoff's voltage law, stating that the sum of voltages around a closed loop is zero.

The coupling goes in two directions:
\begin{itemize}
\item Circuit to device: The node potentials at the terminals $\Gamma_D^j$ prescribe the boundary potential, $V_D=f_V(u)$ on $\Gamma_D=\bigcup_j\Gamma_D^j$.
\item Device to circuit: The total current through one contact $\Gamma_D^j$,
\begin{align*}
  I_D^j[J;u] = -\int_{\Gamma_D^j}(J-\pa_t\na V)\cdot\nu d\sigma,
  \quad J = J_n+J_p+J_Q,
\end{align*}
is the sum of the particle and displacement currents and enters \eqref{6.1} through $I_M[J;u] = S(I_D^j)_j$, where $\nu$ is the exterior unit normal vector to $\Gamma_D$, $S$ relates the device contacts to the network nodes, and $S(I_D^j)_j$ is the product between the matrix $S$ and the vector $(I_D^j)_j$. 
\end{itemize}
The surface integral of $J\cdot\nu$ requires more regularity than weak solutions possess. To overcome this issue, $I_D^j$ is written as a volume integral; see \cite[(18)]{JN26}. 

We wish to decouple the differential and algebraic parts. For this, writing $x=(u,i_L,i_V)$ for the unknowns, the network equations become $E\dot{x} = Ax + F[J;x] + s(t)$ with a singular matrix $E$. Under the index-1 topological conditions $\operatorname{ker}(S,A_C,A_R,A_V)^T$ $= \{0\}$ (no cutsets of inductances and/or current sources) and $\operatorname{ker}(Q_{CS}^TA_V)=\{0\}$ (no loops of capacitances and voltage sources), where $Q_{CS}$ is the projection on $\operatorname{ker}(A_C,S)^T$, the system decouples into a differential part for $y=Px$ and an algebraic part for $z=(I-P)x$, where $I-P$ is the projector onto $\operatorname{ker}E$ along $\operatorname{ran}E$,
\begin{align}\label{6.dae}
  \frac{dy}{dt} = PE_1^{-1}(A_1y+F[J;y]+s(t)), \quad
  z = (I-P)E_1^{-1}(A_1y+s(t)),
\end{align} 
where $E_1=E-A(I-P)$ and $A_1=AP$. 

The analysis of the coupled device equations \eqref{2.mass}--\eqref{2.V} and network equations \eqref{6.dae} is based, similarly as in the previous sections, on uniform bounds derived from the energy inequality. The free energy is now the sum of the device energy $H$, defined in \eqref{2.H}, and the circuit energy
\begin{align*}
  H_c = \frac12 y^T(E_1-\pi^TSMS^T\pi)y,
\end{align*}
where $\pi x=u$ is a projection operator, the matrix $M=(M_{ij})$ encodes the geometric structure of $\pa\Omega$, and $E_1-\pi^TSMS^T\pi$ is positive definite with respect to $y$. More precisely, $M_{ij}=\int_\Omega\na w_i\cdot\na w_j dx$, where $w_i$ solves $\Delta w_i=0$ in $\Omega$, $w_i=\delta_{ij}$ on $\Gamma_D^j$, $\na w_i\cdot\nu=0$ on $\Gamma_N$. The remarkable structural fact is that the coupling terms cancel, i.e., the boundary contribution $u_D\cdot I_D$ arising in the device energy balance is compensated by the corresponding term in the derivative of the network energy. This leads to the energy inequality \eqref{2.ed} with $H$ replaced by $H+H_c$. 

\begin{theorem}[Global existence \cite{JN26}]\label{thm.coup}
Let $d\le 2$. Under some assumptions on the data (in particular, $\Omega$ is two-dimensional) and on the geometry (in particular, $H^2(\Omega)$ regularity of the potential and the index-1 conditions), there exists a weak solution to \eqref{2.mass}--\eqref{2.neuQ} and \eqref{6.dae} with $x(0)=x_0$ and $y(0)=y_0$, such that 
\begin{align*}
  & n,p,Q\in L^2(0,T;H^1(\Omega)), \quad V\in L^2(0,T;H^2(\Omega)), \quad
  y\in H^1(0,T), \\
  & J_n,J_p,J_Q\in L^2(\Omega_T), \quad
  \pa_t n,\pa_t p,\pa_t Q\in L^2(0,T;H^1(\Omega)').
\end{align*}
\end{theorem}

The $H^2(\Omega)$ regularity of the potential (which follows from the geometry assumptions) is needed to give a meaning to the normal derivative at the boundary and hence to the displacement current. Assuming bounded initial data, we are able to infer $L^\infty(\Omega)$ bounds from the method of \cite{JJZ23}. Moreover, supposing strictly positive initial data, we can prove positive lower bounds for $n(t)$, $p(t)$, $Q(t)$. They are proved by a Stampacchia truncation argument, i.e., using the test function $\min\{0,n-m_0 e^{-\mu t}\}$, where $\mu>0$ is chosen so large that the zeroth-order term produced by the Poisson equation has a favorable sign.

The proof of Theorem \ref{thm.coup} relies on a truncation of the drift term, as in the preceding sections, followed by an application of the Leray--Schauder fixed-point theorem. Compactness is established using the energy estimates. The $H^2(\Omega)$-regularity of the potential enables us to evaluate the dissipation associated with the coupling conditions, which, as already mentioned, vanishes. The drift terms are then estimated independently of the truncation parameter by means of a logarithmic-type Gagliardo--Nirenberg inequality, following the approach in \cite[Sec.\ 3]{JJZ23}. At this stage, the restriction to two spatial dimensions is essential. Observe that the existence proof in \cite{AR21} for the coupled drift--diffusion model of an electrical network exploits a monotonicity property of the drift terms, which holds only in the case of two species.

\begin{figure}[ht]
\centering
\begin{tikzpicture}[line width=0.7pt, scale=0.95, transform shape]
  \draw (0,0) -- (6.9,0);
  \draw (0,0) -- (0,1.0);
  \draw (0,1.5) -- (0,2.5);
  \draw (0,2.5) -- (1.05,2.5);
  \draw (2.25,2.5) -- (3.9,2.5);
  \draw (5.4,2.5) -- (6.9,2.5);
  \draw (6.9,2.5) -- (6.9,1.45);
  \draw (6.9,1.05) -- (6.9,0);
  \draw (0,1.25) circle (0.25);
  \node at (0,1.38) {\scriptsize$+$};
  \node at (0,1.11) {\scriptsize$-$};
  \node[left] at (-0.3,1.25) {$v_V(t)$};
  \draw[fill=white] (1.05,2.3) rectangle (2.25,2.7);
  \node at (1.65,3.0) {$R$};
  \draw[fill=white] (3.9,2.24) rectangle (5.4,2.76);
  \draw[line width=2.4pt] (5.33,2.25) -- (5.33,2.75);
  \node at (4.5,2.5) {$\Omega$};
  \node at (3.9,1.95) {\small$\Gamma^1_D$};
  \node at (5.4,1.95) {\small$\Gamma^2_D$};
  \draw (6.55,1.45) -- (7.25,1.45);
  \draw (6.55,1.05) -- (7.25,1.05);
  \node[right] at (7.3,1.25) {$C$};
  \draw (3.45,0) -- (3.45,-0.32);
  \draw (3.19,-0.32) -- (3.71,-0.32);
  \draw (3.29,-0.45) -- (3.61,-0.45);
  \draw (3.39,-0.58) -- (3.51,-0.58);
  \fill (0,2.5) circle (1.4pt);
  \fill (3.0,2.5) circle (1.4pt);
  \fill (6.9,2.5) circle (1.4pt);
  \node at (0.42,2.78) {\small node 1};
  \node at (3.0,2.78) {\small node 2};
  \node at (6.48,2.78) {\small node 3};
\end{tikzpicture}
\caption{The memristor $\Omega$ with terminals $\Gamma^1_D$ and $\Gamma^2_D$ at the nodes~2 and~3, in series with a resistor $R$ and a voltage source, and loaded by a capacitor $C$.}
\label{fig}
\end{figure}
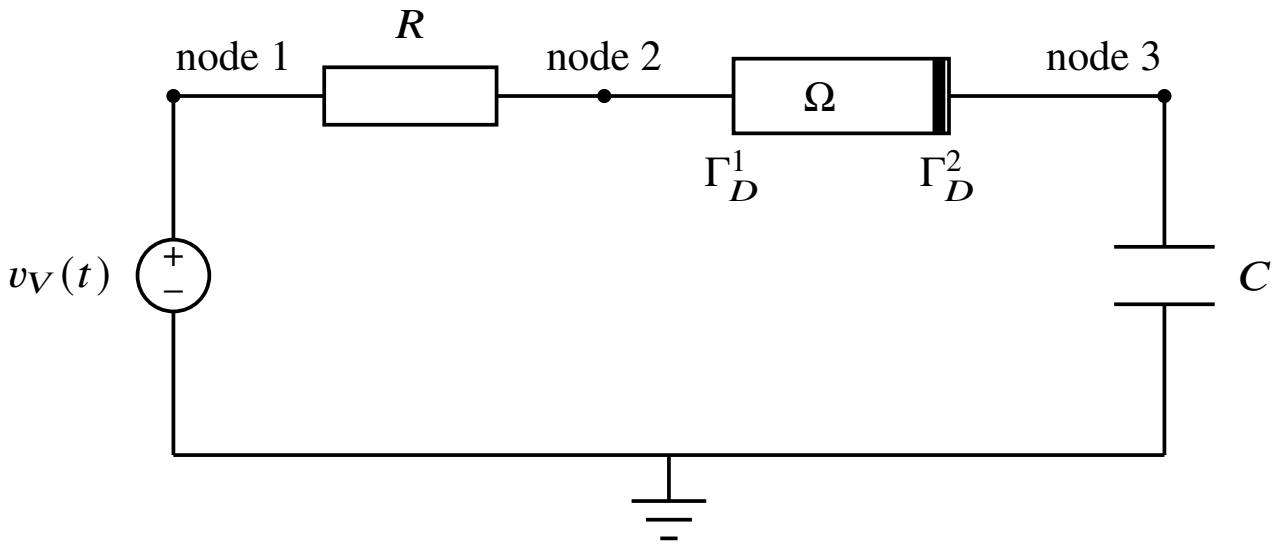

The abstract setting can be made concrete in the following example, modeling a memristor in a $RC$ circuit; see Figure \ref{fig}. A voltage source $v_V(t)$ connects the ground to node 1, a resistor $R$ connects node 1 to node 2, the memristor has its terminal $\Gamma_D^1$ at node 2 and $\Gamma_D^2$ at node 3, and a capacitor $C$ connects node 3 to the ground. The unknowns are the potentials $u = (u_1,u_2,u_3)$ at the nodes and the current $i_V$ through the voltage source. With the canonical basis $e_1,e_2,e_3$ of $\R^3$, we have $A_C=e_3$, $A_R=e_1-e_2$, $A_V=e_1$, and $S=(e_2,e_3)$. This gives $\operatorname{ker}(S,A_C,A_R,A_V)^T = \{0\}$, $\operatorname{ker}(A_C,S)^T=\operatorname{span}\{e_1\}$ so that $Q_{CS}=\operatorname{diag}(1,0,0)$ and $Q_{CS}^TA_V = e_1^Te_1 = 1\neq 0$, implying that $\operatorname{ker}(Q_{CS}^TA_V)=\{0\}$. This means that the index-1 conditions are fulfilled. Equations \eqref{6.1}--\eqref{6.2} reduce to
\begin{align*}
  & R^{-1}(u_1-u_2) + i_V = 0, \quad 
  -R^{-1}(u_1-u_2) + I_D^1[J;u] = 0, \\
  & C\frac{du_3}{dt} + I_D^2[J;u] = 0, \quad -u_1 = v_V(t),
\end{align*}
coupled to the device through $V_D=V_{\rm bi}+u_2$ on $\Gamma_D^1$ and $V_D=V_{\rm bi}+u_3$ on $\Gamma_D^2$, where $V_{\rm bi}$ is the built-in potential determined by the doping profile \cite{Jue09}. The decoupling can be made explicit: $y = Px = (u_2,u_3)$, $z = (I-P)x = (u_1,i_V)$, where $P=\operatorname{diag}(0,1,1,0)$. The potentials at the two device terminals are the differential variables, while the potential at the nodes behind the resistor and the current through the source are the algebraic ones. Equations \eqref{6.dae} become
\begin{align*}
  & M_{11}\frac{d}{dt}(u_2-u_3) = -R^{-1}(v_V+u_2) - I_1[J;u_D], \quad
  C\frac{du_3}{dt} = -R^{-1}(v_V+u_2), \\
  & u_1 = -v_V(t), \quad i_V = R^{-1}(v_V+u_2).
\end{align*}
Thus, the circuit contributes a two-dimensional differential system for the terminal potentials, driven by the source $v_V$ and by the volume integral $I_1[J;u_D]$ (different from $I_D^1$) coming from the drift--diffusion system, and feeding back into it through the Dirichlet data $V_D=V_{\rm bi}+u_2$ at $x=0$ and $V_D=V_{\rm bi}+u_3$ at $x=L$. In one space dimension $\Omega=(0,L)$, we can compute everything explicitly: $M_{11}=1/L$ and $I_1[J;u_D] = L^{-1}\int_0^L Jdx$. 

\section{Perspectives and open problems}\label{sec.open}

Networks of memristive devices are designed to emulate learning and plasticity \cite[Chap.\ 19]{Ger14}. Learning in neuromorphic hardware can be realized through stable vacancy configurations that retain their resistance states even in the absence of external voltage stimuli. A single short pulse produces a transient conductance change that decays afterwards, because diffusion relaxes the vacancy profile once the field is switched off. This may be interpreted as short-term plasticity, the analogue of the Markram--Tsodyks model in synapses \cite{MT96}. 

Repeated pulses, in contrast, displace enough vacancies for the new profile to persist on the relevant time scale, which corresponds to long-term plasticity. Volatile and nonvolatile devices realizing the two regimes are compared in \cite{Wan17}. This spike-timing dependent plasticity has been realized with memristive synapses driven by CMOS (Complementary Metal Oxide Semiconductor) neurons \cite{Jo10} and in fully passive memristive networks performing coincidence detection \cite{Pre18}. 

At the circuit level, the devices are often arranged in crossbar arrays, which are regular, grid-like electronic structures in which memristors are placed at the intersections of perpendicular lines. Applying the voltages $u_i$ to the rows, Kirchhoff's current law gives the current in column $j$ as $I_j=\sum_i G_{ij}u_i$, where $G_{ij}$ is the conductance of the device at the cross point $(i,j)$. Then a matrix--vector
multiplication, the elementary operation of a neural network layer, is performed in one step and in the analog domain, with the weights stored as physical conductances \cite{IW18}. This is the situation in which the device--network coupling of Section \ref{sec.coupl} becomes relevant, since the node potentials solve the \emph{full} network system and cannot be prescribed cell by cell. In the present framework, the synaptic weight is a functional of the vacancy profile $Q(\cdot,t)$, and the learning rule is the dynamics of the equation for $Q$. The compact models of circuit design, which postulate an ordinary differential equation for a scalar state variable, may be regarded as reductions of it. A rigorous derivation of such a reduction, and a justification of the learning window in terms of the diffusion coefficients and the Debye length, seem to be open.

Experimentally, resistive switching in oxide memristors is typically governed by conductive filaments, which are thin, nanoscale channels of oxygen vacancies that are stable over long times. The drift--diffusion model reproduces the memory effect, but it smooths out the filaments. The reason is that the model is a formal gradient flow of the free energy that is convex in the densities, so the diffusion is regularizing and the equilibrium is unique for given mass and boundary data, whereas filaments are a mechanism of aggregation and require, for instance, an attractive nonlocal or cross-diffusive interaction, a nonconvex free energy, or a strong feedback through a concentrated field. 

We mention briefly some possible remedies. One option is the modeling of Joule self-heating, since the dissipation $J\cdot\na V$ heats the device and the mobility and generation of vacancies (not modeled here) grow with the temperature, yielding a positive feedback that may localize the current \cite{GLN21,Wac90}. Furthermore, vacancy recombination--generation terms can provide the nonlinearity needed for bistability \cite{Gae83}. Finally, volume filling (as in the Blakemore statistics of Section \ref{sec.fdb}) together with cross diffusion (as in the energy-transport model of \cite{Jue09}) leads to a diffusion matrix that is only positive semidefinite and may produce aggregation effects, as in cell-adhesion models \cite{CMSW25}.

We close with some open mathematical problems:
\begin{itemize}
\item Only weak--strong uniqueness for the degenerate drift--diffusion model is known \cite{JV24}, assuming strong regularity for $\na V$, which is incompatible with the mixed boundary conditions. The question whether the regularity can be weakened to $\na V\in L^r(\Omega)$ with $r>3$ is open, even for the two-species model \cite{DGJ01}. 
\item Boundedness of the weak solutions holds in the degenerate model for exponents $\alpha>\alpha^*$ and for Fermi--Dirac statistics, but it is open for linear diffusion in three dimensions. The difficulty is the estimation of the drift term, and it is unclear whether this is a technical issue or not.
\item When the boundary data are in thermal equilibrium (vanishing fluxes), the free energy is a Lyapunov functional along the solutions, and the formal gradient-flow structure suggests that the solutions converge exponentially fast to the unique equilibrium state as $t\to\infty$. The difficulty is to relate the energy dissipation to the internal energy density. An even more difficult question is the long-time behavior towards a non-equilibrium steady state, since the gradient-flow or entropy methods do not directly apply to this situation. This is also open for the two-species model.
\item The dynamics of electrons and holes occur on a much faster time-scale than that of oxygen vacancies. Taking the fast-relaxation limit therefore yields a reduced model in which the filament structure may exhibit better stability than in the full system. A rigorous justification of this limit, together with the mathematical analysis of the resulting reduced model, remains an open problem.
\item The numerical analysis of Section \ref{sec.fvm} concerns linear diffusion only. Scharfetter--Gummel-type schemes for the degenerate model of Section \ref{sec.deg} and for the Fermi--Dirac model of Section
\ref{sec.fdb} still have to be designed and analyzed. Generalized Scharfetter--Gummel fluxes like in \cite{Bes12,JLS26} are natural candidates. Error estimates, as opposed to plain convergence, are
open even for linear diffusion, since they seem to require at least bounded solutions and hence, at present, the restriction to two space dimensions.
\item A structure-preserving discretization of the coupled device--circuit system of Section \ref{sec.coupl} is also missing. The point is to preserve the cancellation of the coupling terms on the discrete level, that is, to design a scheme for which the discrete device energy and the discrete network energy interact without dissipation. This would provide a simulation tool for entire memristive
circuits.
\end{itemize}


\ethics{Competing Interests}{The author acknowledges partial support from the Austrian Science Fund (FWF), grant 10.55776/PAT2687825, and from the Austrian Federal Ministry for Women, Science and Research and implemented by \"OAD, project MULT09/2025. This work has received funding from the European Research Council (ERC) under the European Union's Horizon 2020 research and innovation programme, ERC Advanced Grant NEUROMORPH, no.~101018153.}


\end{document}